\documentclass[11pt]{amsart}
\usepackage{amsmath,amsthm,amscd,amsfonts,amssymb,epic,eepic,bbm, graphicx, youngtab,txfonts, ytableau}
\usepackage{tikz,color,graphicx,tikz-cd,xcolor,tkz-euclide}
\usepackage[draft]{hyperref}
\usepackage{enumerate}
\usepackage{array}
\usepackage{mathtools}
\usepackage{forest}
\usepackage{graphicx}
\usepackage{adjustbox}
\usepackage{float}
\usepackage[normalem]{ulem}

\usepackage{kotex-logo}

\usepackage[T1]{fontenc}
\PassOptionsToPackage{no-math}{fontspec}
\usepackage{iftex}

\ifPDFTeX
\usepackage[finemath]{kotex}
\usepackage{dhucs-nanumfont}
\fi

\ifXeTeX
\usepackage[unfonts]{kotex}
\xetexkofontregime{latin}[puncts=prevfont, colons=prevfont, cjksymbols=hangul]

\defaultfontfeatures+{
Ligatures          = TeX,
ItalicFont         = *,
ItalicFeatures     = {FakeSlant=.17}, 
BoldItalicFeatures = {FakeSlant=.17},
}

\fi

\numberwithin{equation}{section}
\allowdisplaybreaks

\catcode`\@=11
\@namedef{subjclassname@2020}{%
  \textup{2020} Mathematics Subject Classification}
\catcode`\@=12

\newtheorem{thm}{Theorem}[section]
\newtheorem{cor}[thm]{Corollary}

\newtheorem{lem}[thm]{Lemma}

\newtheorem{rem}[thm]{Remark}

\theoremstyle{definition}

\theoremstyle{remark}

\DeclareMathOperator\fdes{fdes}
\DeclareMathOperator\rank{rank}

\DeclareMathOperator\height{ht}

\DeclareMathOperator\ud{ud}
\DeclareMathOperator\dist{dist}

\def\Z{\mathbb{Z}}

\newcommand\deli{:}
\def\IS{\mathcal{IS}}

\newcommand\Hw[1]{\mathcal{H}_{#1}}

\newcommand\wtd[1]{{#1}}
\newcommand\pex[1]{^{(#1)}}
\newcommand\north{\mathrm{\bf{n}}}

\title
{
$(102,000)$-Avoiding Inversion Sequences: Bijections with $4$-Ary Trees and Refined Enumeration
}

\author{Soon-Yi Kang}
\address{Department of Mathematics, Kangwon National University, Chuncheon, 24341, South Korea}
\email{sy2kang@kangwon.ac.kr}

\author{Sangwook Kim$^\dag$}
\address{Department of Mathematics, Chonnam National University, Gwangju, 61186, South Korea}
\email{swkim.math@chonnam.ac.kr}
\thanks{\dag Corresponding author}

\author{Seonkyung Kim}
\address{Department of Mathematics, Kangwon National University, Chuncheon, 24341, South Korea}
\email{cbr9r7022@kangwon.ac.kr}

\author{Seunghyun Seo}
\address{Department of Mathematics Education, Kangwon National University, Chuncheon, 24341, South Korea}
\email{shyunseo@kangwon.ac.kr}


\begin{document}

\begin{abstract}
In this article, we study $(102,000)$-avoiding inversion sequences.
We show that the number of $(102, 000)$-avoiding inversion sequences with a fixed number of distinct elements whose maximum element occurs exactly once is given by the $3$-Fuss-Catalan numbers by identifying the corresponding lattice paths and constructing a recursive one-to-one correspondence to full $4$-ary trees.
As a consequence, we enumerate the number of $(102,000)$-avoiding inversion sequences with fixed number of distinct elements and fixed rank by providing a bijection with the set of ordered forests of a fixed number of full $4$-ary trees with a fixed number of internal vertices.
We also provide explicit closed formulas for the refined enumeration of $(102,000)$-avoiding inversion sequences with respect to their length, number of distinct elements, and rank.
\end{abstract}

\maketitle
    
\section{Introduction}

An \emph{inversion sequence of length \( n \)} is an integer sequence \( e=(e_1, e_2, \dots, e_n) \) satisfying 
\( 0 \leq e_i <i \) for all \( i \in [n] \).
{The study of pattern avoidance in permutations has a long history spanning more than fifty years (see Kitaev~\cite{Kitaev11} for a comprehensive survey). 
By contrast, pattern avoidance in inversion sequences has been studied more recently, initiated independently around 2015 by Corteel et al.~\cite{CMSW16} and by Mansour and Shattuck~\cite{MS15}.}
These pioneering works investigated inversion sequences avoiding patterns of length three.
{Yan and Lin~\cite{YanLin20} later performed a systematic study of inversion sequences avoiding pairs of length‑three patterns, resolving 78 cases and leaving 32 open.
Of these remaining cases, Kotsireas, Mansour, and Y{\i}ld{\i}r{\i}m~\cite{KMY24} enumerated eight cases, while one further case was settled independently by Chen and Lin~\cite{ChenLin24} and by Pantone~\cite{Pantone24}. 
Most recently, Testart~\cite{Testart24} closed the remaining gaps, completing the full enumeration of inversion sequences avoiding one or two patterns of length three.}

{In several instances, statistics on inversion sequences not only refine the enumeration of pattern‑avoiding inversion sequences but also reveal connections to statistics on other combinatorial structures.}
Such statistics include the number of distinct 
elements,
 the number of zeros, the number of repeats, the number of maximal elements, and the maximum value 
(see~\cite{CJL19, CMSW16, MS15, MartinezSavage18, YanLin20}). 
{In particular, numerous studies have addressed the enumeration of pattern-avoiding inversion sequences with a given length and a fixed number of distinct elements.}
Corteel et al.~\cite{CMSW16} derived a recurrence relation for the case of $000$-avoiding inversion sequences.
Martinez and Savage~\cite{MartinezSavage18} studied 
inversion sequences avoiding $(100, 011)$ and conjectured enumerative results for those avoiding $(000, 101)$ and $(000, 110)$. 
These conjectures were subsequently confirmed by Cao, Jin, and Lin~\cite{CJL19}.

In~\cite{HKSS24}, Huh et al. investigated three statistics on $(101,102)$-avoiding inversion sequences and three on $(101,021)$-avoiding inversion sequences.
They obtained refined enumerative results for these pattern‑ avoiding inversion sequences classified by these statistics, and identified correspondences with related statistics on other combinatorial families including 
Schr\"{o}der paths without triple descents, $(2341, 2431, 3241)$-avoiding permutations, and weighted ordered trees
by introducing the notion of $F$-paths.
Subsequently, Huh et al.~\cite{HKSS25} introduced a {new} statistic 
called \emph{rank} on $102$-avoiding inversion sequences, extending one of the {statistics} defined for $(101, 102)$-avoiding inversion sequences  in~\cite{HKSS24}.
They constructed a bijection between the set of $102$-avoiding inversion sequences with a fixed rank and the set of $2$-Schr\"{o}der paths having neither peaks nor valleys that end with a diagonal step and possessing a fixed number of blocks by introducing labeled $F$-paths.

In this article, we focus on $(102,000)$-avoiding inversion sequences.
For an inversion sequence $e$, let $\dist(e)$ denote the number of distinct entries.
If $e$ avoids the pattern $102$, its first descent occurs at an entry equal to $\max(e)$. 
Writing $\fdes(e)$ for the position of the first descent, with the convention $e_{n+1} = -1$, define $\rank(e) = \fdes(e) - \max(e) - 1$.
For nonnegative integers $n, m, t$, let $\IS_{n,t}^{(m)} (102, 000)$ be the set of all $(102,000)$-avoiding inversion sequences $e$ with length $n$, $\dist(e) = m$, and $\rank(e) = t$.
Kim et al.~\cite{KSS26} obtained a trivariate generating function for $\left|\IS_{n,t}^{(m)} (102, 000)\right|$ by introducing simple $H$-paths.
They provided a one-to-one correspondence between $\IS_{n,t}^{(m)} (102, 000)$ and the set of simple $H$-paths $R$ of {semilength} $n$ and height $t$ satisfying that $R$ has $m$ up/down steps and does not start with the north step $(0,1)$.
In particular, they showed that both the number of (102, 000)-avoiding inversion sequences
with a fixed number of distinct elements whose maximum element occurs exactly once
and the number of those whose rank is zero are given by the 3-Fuss--Catalan numbers
via simple $H$-paths that start with the up step $(1,1)$ and end with the north step $(0,1)$.

They also provided closed formulas for $\left|\IS_{n,t}^{(m)} (102, 000)\right|$ with $(n,m)$ fixed and with $(m,t)$ fixed, respectively.
Several questions were left open there:
to find a bijective proof for the closed formula with $(m,t)$ fixed,
to find closed formulas with $(n,m,t)$ fixed and with $(n,t)$ fixed, respectively, and to find a simpler formula with $(n,m)$ fixed. Those questions are answered in this article.

A \emph{full \(4\)-ary tree} is a rooted plane tree in which every internal vertex has exactly four children.
It is well-known that full \(4\)-ary trees are enumerated by $3$-Fuss-Catalan numbers.
We first provide a bijection between the set of
simple $H$-paths with $m$ up/down steps that start with the up step $(1,1)$ and end with the north step $(0,1)$ and the set of full $4$-ary trees with $m$ internal vertices. 
Then we give a bijective proof for the number of $(102,000)$-{avoiding} inversion sequences with fixed number of distinct elements and fixed rank by using ordered forests of full $4$-ary trees.

The rest of the paper is organized as follows.
Section~\ref{sec:preliminaries} introduces the necessary definitions and background.
In Section~\ref{sec:full-4-ary-trees}, we give a bijective proof for the number of $(102,000)$-{avoiding} inversion sequences with fixed number of distinct elements and fixed rank.
In Section~\ref{sec-refined-enumeration}, we enumerate $(102,000)$-{avoiding} inversion sequences with fixed {length}, number of distinct elements and rank.

\section{Preliminaries}
\label{sec:preliminaries}

In this section, we provide definitions for the objects we discuss in this article.

\subsection{Pattern avoiding inversion sequences}
An integer sequence $e=(e_1, e_2, \dots, e_n)$ is called an \emph{inversion sequence of length $n$}
if 
$0 \leq e_i < i$ for all $i \in [n]:=\{ 1,2,\dots,n \}$.

Pattern avoidance in inversion sequences can be defined in a similar way 
to that in permutations.
Given a word \(w\) of nonnegative integers,
let the word obtained by replacing the $i$-th smallest entry in $w$ with $i-1$
be called the \emph{reduction} of $w$.
We say that an inversion sequence \( e=(e_1, e_2, \dots, e_n) \) 
\emph{contains} the pattern $w$
if there exist some indices $i_1 < i_2 < \dots < i_k$ 
such that the reduction of $e_{i_1} e_{i_2} \dots e_{i_k}$ is $w$.
Otherwise, $e$ is said to \emph{avoid} the pattern $w$.
Let $\IS_n$ denote the set of inversion sequences of length $n$ and 
$\IS_n(w_1, \dots, w_r)$ denote the set of inversion sequences of length $n$ avoiding all the patterns $w_1, \dots, w_r$.

We denote the largest 
integer in $e$ by $\max(e)$.
We also denote by \( \fdes(e) \) 
the position $p$ of the first descent, i.e.,
\begin{align*}
  e_1 \leq e_2\leq \dots \leq e_p > e_{p+1}
\end{align*}
with $e_{n+1} = -1$.
For 
$e=(e_1, e_2, \dots, e_n) \in \IS_n(102,000)$,
if $p \!= \fdes(e)$,
then 
$e_p = \max(e)$.
In this case, we define 
\begin{align*}
\rank(e) 
:= \fdes(e) - \max(e) - 1
= (p - 1) - e_p \geq 0.
\end{align*}
Let $\IS_{n,t}(102, 000)$ denote the set of inversion sequences $e \in \IS_n (102, 000)$ with $\rank (e) = t$.

Given an inversion sequence $e = (e_1, e_2, \dots, e_n) \in \IS_n(102,000)$, let
$$\dist(e)=\dist(e_1, e_2, \ldots, e_{n}):=\left|\{e_i : 1\le i\le n\}\right|.$$

We denote by \(\mathcal{IS}_n^{(m)}(102,000)\) the set of inversion sequences \(e\in\mathcal{IS}_n(102,000)\) with \(\operatorname{dist}(e)=m\), and by \(\mathcal{IS}_{n,t}^{(m)}(102,000)\) the set of \(e\in\mathcal{IS}_n^{(m)}(102,000)\) with \(\operatorname{rank}(e)=t\). 
{By 
convention, the set $\IS_{0}(102,000)$ is a singleton containing the empty sequence $\emptyset$ with $\dist(\emptyset)=\rank(\emptyset)=0$. }
Since each value occurs at most twice in an inversion sequence avoiding 000, we have \(n\le 2m\). On the other hand, clearly \(m\le n\). Thus \(m\le n\le 2m\). 
We therefore define
\[
\mathcal{IS}_{*,t}^{(m)}(102,000)
:=\bigcup_{n=m}^{2m}\mathcal{IS}_{n,t}^{(m)}(102,000).
\]

\subsection{Simple $H$-paths}

In \cite{KSS26}, Kim et al.\ introduced \emph{simple $H$-paths} and constructed a bijection between 
$(102, 000)$-avoiding
inversion sequences and simple $H$-paths. 
A \emph{simple $H$-path of semilength $\ell$} is a lattice path in $\Z^2$
that starts at the origin and does not go below the line $y=x$
as a sequence of lattice points
$$\left((x_0, y_0), (x_1, y_1), \dots, (x_{\ell}, y_{\ell})\right)$$
of which every step $(x_{j} - x_{j-1}, y_{j}-y_{j-1})$, denoted by $s_j$, 
is 
in the set
$$H:=
\{(0,b): b=1 \text{ or } b\leq -1\} \cup
\{(a,b) \deli a\geq 1,~b\leq 1\}
$$
and 
$$\{s_j, s_{j+1}\} \not\subseteq\{(0,b): b=1 \text{ or } b\leq -1\},$$ 
for all $1\leq j\leq \ell - 1$.
Let $\mathcal H_\ell$ denote the set of all simple
$H$-paths of semilength $\ell$.

Given a simple $H$-path 
$R = \left((0, 0), (x_1, y_1), \dots, (x_\ell, y_\ell)\right)$,
define the \emph{height} of $R$
by the value $y_\ell-x_\ell$ of the last lattice point $(x_\ell, y_\ell)$ of $R$
and denote it by $\height(R)$.
Let $\Hw{\ell,t}$ be the set of $R$ in $\Hw{\ell}$ with $\height(R) = t$.

\begin{figure}[t]
\centering
  \begin{tikzpicture}[scale=0.45]
    \pgfmathsetmacro{\n}{15}
    \pgfmathsetmacro{\m}{\n+1}
    \draw[gray!30, ultra thin] (0,0) grid (\n,\n);
    \draw [-stealth] (0,0) -- (\m,0);
    \draw [-stealth] (0,0) -- (0,\m);
    \draw [dashed] (0,0) -- (\n,\n);

\coordinate (0) at (0,0);
\coordinate (1) at (0,1);
\coordinate (2) at (1,2);
\coordinate (3) at (1,3); 
\coordinate (4) at (2,4);
\coordinate (5) at (4,5);
\coordinate (6) at (4,6);
\coordinate (7) at (5,6);
\coordinate (8) at (6,7);
\coordinate (9) at (6,8);
\coordinate (10) at (7,9);
\coordinate (11) at (7,7);
\coordinate (12) at (8,8);
\coordinate (13) at (8,9);
\coordinate (14) at (9,10);
\coordinate (15) at (9,11);
\coordinate (16) at (10,12);
\coordinate (17) at (10,13);
\coordinate (18) at (11,14);
\coordinate (19) at (11,15);
\coordinate (20) at (12,14);
\coordinate (21) at (12,13);
\coordinate (22) at (13,14);
\coordinate (23) at (13,15);

\foreach \i in {0,...,23}{
  \filldraw (\i) circle (4pt);
}

\foreach \i in {1,...,23}{
  \pgfmathtruncatemacro{\j}{\i-1}
  \draw[ultra thick] (\j) -- (\i);
}

\node at (0,0) [below left] {\footnotesize $O$};

\foreach \i in {5,10,15}{
  \node at (\i,0) [below] {\footnotesize $\i$};
  \node at (0,\i) [left] {\footnotesize $\i$};
    }
    \node at (9.5,14.5) [] {$R$};
  \end{tikzpicture}
\caption{A simple $H$-path $R$}
\label{fig:F}
\end{figure}
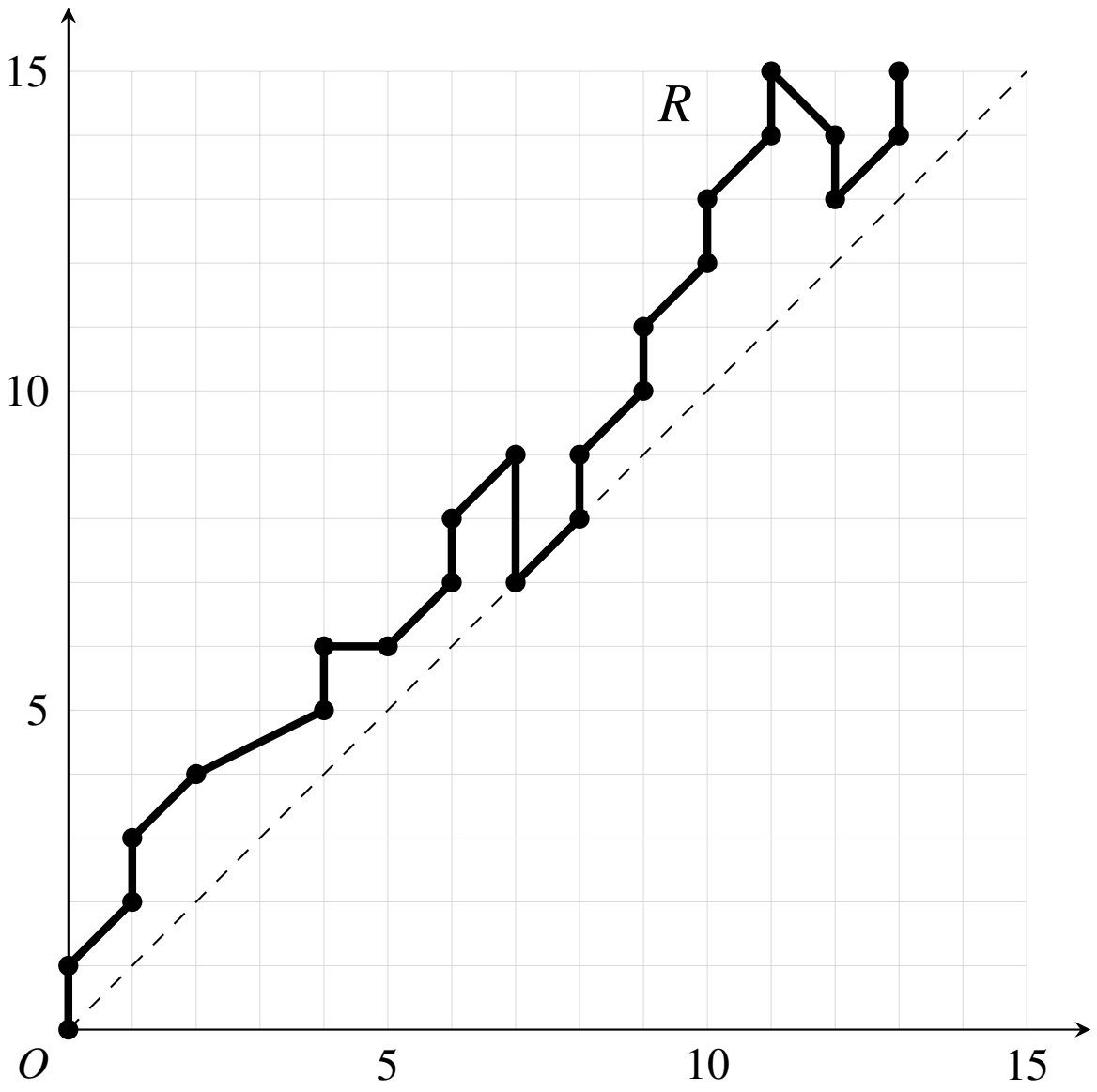

For each step $(a,b)$ in a simple $H$-path $R$, we call a step $(a,b)$ 
\begin{itemize}
\item \emph{north} if $a=0$ and $b=1$,
\item \emph{south} if $a=0$ and $b\le-1$,
\item \emph{UD} (up or down) if $a\ge1$.
\end{itemize}
Given a simple $H$-path $R$, let $\ud(R)$ be the number of UD-steps in $R$. 
We denote the set of simple $H$-paths of semilength $\ell$ with $\ud(R)=m$ by $\Hw{\ell}^{(m)}$, and the set of those with
$\height(R)=t$ by $\Hw{\ell,t}^{(m)}$, respectively.
Since no two steps of north or south type can be consecutive, \(\mathcal H_\ell^{(m)}\) is nonempty only if \(m\le \ell\le 2m+1\).
Define
\[
{\mathcal H}_{\ast,t}^{(m)}
:=\bigcup_{\ell= m}^{2m+1}\mathcal H_{\ell,t}^{(m)}.
\]
The simple $H$-path $R$ illustrated in Figure~\ref{fig:F} has semilength $23$, with ${\ud}(R)=12$ and ${\height}(R)=2$.

\subsection{A Bijection and families of simple $H$-paths}

The bijection established by Kim et al. in~\cite[Lemma 3.3]{KSS26} yields the following correspondence between the sets defined above. We first describe this bijection directly in terms of the steps of a simple \(H\)-path.

Starting with \(e=(0)\), we read the steps of a simple \(H\)-path from left to right and construct an inversion sequence recursively. Suppose that the sequence constructed so far is \(\hat e\), and let \(M=\max(\hat e)\) and \(p=\operatorname{fdes}(\hat e)\). 

We proceed according to the next steps.
\begin{enumerate}
\item If the next step is a north step \((0,1)\), insert \(M\) immediately after the \(p\)-th entry of \(\hat e\).

\item If the next step is a UD-step \((a,b)\) not followed by a south step, insert \(M+a\) immediately after the \((p+b-1)\)-th entry of \(\hat e\).

\item If the next step is a UD-step \((a,b)\) followed by a south step \((0,c)\), insert two copies of \(M+a\) immediately after the \((p+b+c-1)\)-th and \((p+b-1)\)-th entries of \(\hat e\), respectively.
\end{enumerate}
Denote the resulting map by \(\Phi\).

\begin{lem}\label{lem:102000m}
For nonnegative integers \(m\) and \(t\), the map  \(\Phi\) induces a bijection 
\[
\Phi:
\mathcal H_{\ast,t}^{(m)}
\longrightarrow
\mathcal{IS}_{\ast,t}^{(m+1)}(102,000).
\]
\end{lem}
We next introduce three classes of simple \(H\)-paths that will be used in the next section.
Let \(\mathcal D_{n,t}^{(m)}\) be the subset of \(\mathcal H_{n,t}^{(m)}\) consisting of paths that do not start with a north step. Elements of \(\bigcup_{n,m\ge 0}\mathcal D_{n,t}^{(m)}\) are called \(\mathcal D_t\)-paths. There is a canonical bijection between \(\mathcal H_{n,t}^{(m)}\) and \(\mathcal D_{n+1,t}^{(m+1)}\), obtained by prepending the UD-step \((1,1)\) to each path in \(\mathcal H_{n,t}^{(m)}\).
Let \(\mathcal A_n^{(m)}\) be the subset of \(\mathcal H_{n,0}^{(m)}\) consisting of paths that start with the up step $(1,1)$ and end with a UD-step.
Elements of \(\bigcup_{n,m\ge 1}\mathcal A_n^{(m)}\) are called \(\mathcal A\)-paths.

For $n \ge 2$ and $m \ge 1$, let \(\mathcal B_n^{(m)}\) be the subset of \(\mathcal H_n^{(m)}\) consisting of paths that start with the up step $(1,1)$ and end with a north step $(0,1)$. 
By convention, we set \(\mathcal B_0^{(0)} = \{ (0,0) \}\) and \(\mathcal B_n^{(0)} = \emptyset\) for $n \ge 1$.
Elements of \(\bigcup_{n,m\ge 0}\mathcal B_n^{(m)}\) are called \(\mathcal B\)-paths. 
Figure~\ref{fig:paths} illustrates all $22$ \(\mathcal B\)-paths with $3$ UD-steps.

\newcommand{\bpath}[7]{%
	\begin{tikzpicture}[scale=0.5]
		\foreach \i in {0,...,#4} {
			\foreach \j in {0,...,#5} {
				\filldraw[fill=gray!70, color=gray!70] (\i,\j) circle (2.5pt);
			}
		}
		
		\draw (0,0) -- (#4,0);
		\draw (0,0) -- (0,#5);
		\draw[color=gray!70] (0,0) -- ({min(#4,#5)}, {min(#4,#5)});
		
		\draw[ultra thick, mark=*, mark size=3pt] plot coordinates { #6 };
		
		\def\temp{#7}
		\ifx\temp\empty\else
		\draw[ultra thick, red, mark=*, mark size=3pt] #7;
		\fi
		
		\node at (#4/2, -1.5) {\scriptsize{\( {Q}_{#1}=#3 \)}};
	\end{tikzpicture}%
}

\begin{figure}[htbp]
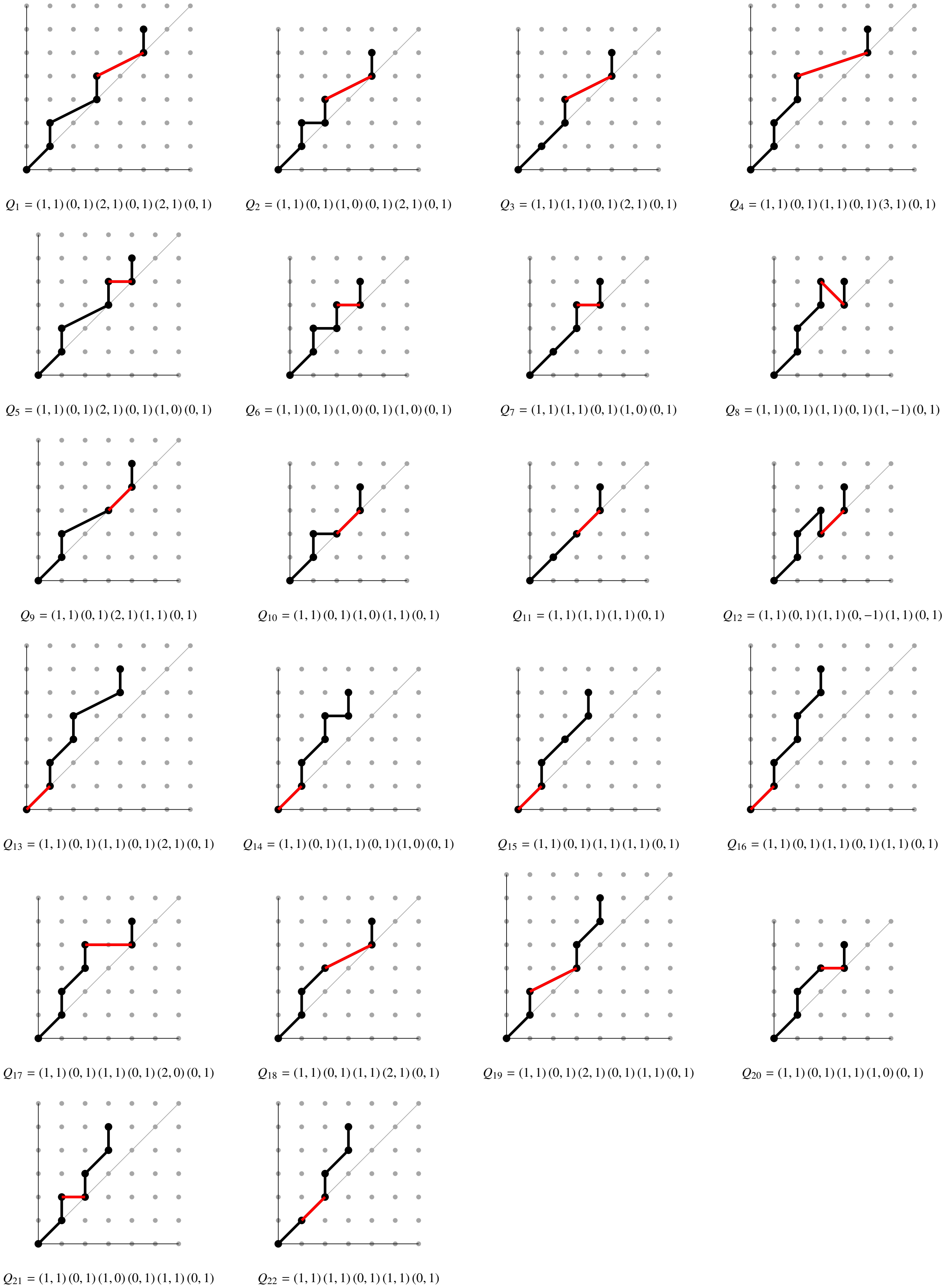

	\centering
	\begin{adjustbox}{max width=\textwidth}
		\renewcommand{\arraystretch}{2.5}
		\begin{tabular}{cccc}
			
			\bpath{1}{6}{(1,1)\, (0,1)\, (2,1)\, (0,1)\, (2,1)\, (0,1)}{7}{7}{(0,0) (1,1) (1,2) (3,3) (3,4) (5,5) (5,6)}{(3,4)--(5,5)} &
			\bpath{2}{6}{(1,1)\, (0,1)\, (1,0)\, (0,1)\, (2,1)\, (0,1)}{6}{6}{(0,0) (1,1) (1,2) (2,2) (2,3) (4,4) (4,5)}{(2,3)--(4,4)} &
			\bpath{3}{5}{(1,1)\, (1,1)\, (0,1)\, (2,1)\, (0,1)}{6}{6}{(0,0) (1,1) (2,2) (2,3) (4,4) (4,5)}{(2,3)--(4,4)} &
			\bpath{4}{6}{(1,1)\, (0,1)\, (1,1)\, (0,1)\, (3,1)\, (0,1)}{7}{7}{(0,0) (1,1) (1,2) (2,3) (2,4) (5,5) (5,6)}{(2,4)--(5,5)} \\
			
			\bpath{5}{6}{(1,1)\, (0,1)\, (2,1)\, (0,1)\, (1,0)\, (0,1)}{6}{6}{(0,0) (1,1) (1,2) (3,3) (3,4) (4,4) (4,5)}{(3,4)--(4,4)} &
			\bpath{6}{6}{(1,1)\, (0,1)\, (1,0)\, (0,1)\, (1,0)\, (0,1)}{5}{5}{(0,0) (1,1) (1,2) (2,2) (2,3) (3,3) (3,4)}{(2,3)--(3,3)} &
			\bpath{7}{5}{(1,1)\, (1,1)\, (0,1)\, (1,0)\, (0,1)}{5}{5}{(0,0) (1,1) (2,2) (2,3) (3,3) (3,4)}{(2,3)--(3,3)} &
			\bpath{8}{6}{(1,1)\, (0,1)\, (1,1)\, (0,1)\, (1,-1)\, (0,1)}{5}{5}{(0,0) (1,1) (1,2) (2,3) (2,4) (3,3) (3,4)}{(2,4)--(3,3)} \\
			
			\bpath{9}{5}{(1,1)\, (0,1)\, (2,1)\, (1,1)\, (0,1)}{6}{6}{(0,0) (1,1) (1,2) (3,3) (4,4) (4,5)}{(3,3)--(4,4)} &
			\bpath{10}{5}{(1,1)\, (0,1)\, (1,0)\, (1,1)\, (0,1)}{5}{5}{(0,0) (1,1) (1,2) (2,2) (3,3) (3,4)}{(2,2)--(3,3)} &
			\bpath{11}{4}{(1,1)\, (1,1)\, (1,1)\, (0,1)}{5}{5}{(0,0) (1,1) (2,2) (3,3) (3,4)}{(2,2)--(3,3)} &
			\bpath{12}{6}{(1,1)\, (0,1)\, (1,1)\, (0,-1)\, (1,1)\, (0,1)}{5}{5}{(0,0) (1,1) (1,2) (2,3) (2,2) (3,3) (3,4)}{(2,2)--(3,3)} \\
			
			\bpath{13}{6}{(1,1)\, (0,1)\, (1,1)\, (0,1)\, (2,1)\, (0,1)}{7}{7}{(0,0) (1,1) (1,2) (2,3) (2,4) (4,5) (4,6)}{(0,0)--(1,1)} &
			\bpath{14}{6}{(1,1)\, (0,1)\, (1,1)\, (0,1)\, (1,0)\, (0,1)}{6}{6}{(0,0) (1,1) (1,2) (2,3) (2,4) (3,4) (3,5)}{(0,0)--(1,1)} &
			\bpath{15}{5}{(1,1)\, (0,1)\, (1,1)\, (1,1)\, (0,1)}{6}{6}{(0,0) (1,1) (1,2) (2,3) (3,4) (3,5)}{(0,0)--(1,1)} &
			\bpath{16}{6}{(1,1)\, (0,1)\, (1,1)\, (0,1)\, (1,1)\, (0,1)}{7}{7}{(0,0) (1,1) (1,2) (2,3) (2,4) (3,5) (3,6)}{(0,0)--(1,1)} \\
			
			\bpath{17}{6}{(1,1)\, (0,1)\, (1,1)\, (0,1)\, (2,0)\, (0,1)}{6}{6}{(0,0) (1,1) (1,2) (2,3) (2,4) (4,4) (4,5)}{(2,4)--(4,4)} &
			\bpath{18}{5}{(1,1)\, (0,1)\, (1,1)\, (2,1)\, (0,1)}{6}{6}{(0,0) (1,1) (1,2) (2,3) (4,4) (4,5)}{(2,3)--(4,4)} &
			\bpath{19}{6}{(1,1)\, (0,1)\, (2,1)\, (0,1)\, (1,1)\, (0,1)}{7}{7}{(0,0) (1,1) (1,2) (3,3) (3,4) (4,5) (4,6)}{(1,2)--(3,3)} &
			\bpath{20}{5}{(1,1)\, (0,1)\, (1,1)\, (1,0)\, (0,1)}{5}{5}{(0,0) (1,1) (1,2) (2,3) (3,3) (3,4)}{(2,3)--(3,3)} \\
			
			\bpath{21}{6}{(1,1)\, (0,1)\, (1,0)\, (0,1)\, (1,1)\, (0,1)}{6}{6}{(0,0) (1,1) (1,2) (2,2) (2,3) (3,4) (3,5)}{(1,2)--(2,2)} &
			\bpath{22}{5}{(1,1)\, (1,1)\, (0,1)\, (1,1)\, (0,1)}{6}{6}{(0,0) (1,1) (2,2) (2,3) (3,4) (3,5)}{(1,1)--(2,2)} &
			& \\
			
		\end{tabular}
	\end{adjustbox}
	\caption{$\mathcal{B}$-paths with $3$ UD-steps}
	\label{fig:paths}
\end{figure}

The following enumeration formula was established by Kim et al. \cite[Theorem 5.1]{KSS26}, who left the problem of finding a bijective proof open.
\begin{thm}\label{thm:ISmt}
For nonnegative integers $m$ and $t$, we have
\begin{equation*} \label{eq:form-ISmt}
\left|\IS_{\ast,t}\pex{m}(102,000) \right|=
\dfrac{3t+1}{3m+1}\binom{4m-t}{m-t}.\end{equation*}
\end{thm}

In the next section, we give a bijective proof of this formula.

\section{Full $4$-ary trees and ordered full $4$-ary forests}
\label{sec:full-4-ary-trees}
In this section, we give a bijective proof of Theorem~\ref{thm:ISmt}  using full $4$-ary trees and ordered full $4$-ary forests.
A \emph{full \(4\)-ary tree} is a rooted plane tree in which every internal vertex (i.e., a vertex with at least one child) has exactly four children. The four children of each internal vertex are ordered from left to right. An \emph{ordered full \(4\)-ary forest} is a finite sequence of full \(4\)-ary trees.
{We denote the single-leaf tree by $\circ$ and forests
consisting of single-leaf trees by
$(\circ,\circ,\ldots,\circ)$.}
Figure~\ref{fig:trees} illustrates all 22 full \(4\)-ary trees with three internal vertices.

\forestset{
	4ary/.style={
		for tree={
			circle,
			draw=black!70,
			fill=gray!30,
			inner sep=0pt,
			s sep=3mm, 
			l sep=2mm, 
			l=8mm,     
			s=4mm,     
			edge={thick, black!70},
		},
		where n children=0{
			minimum size=3pt,
			fill=gray!40,
		}{
			fill=yellow!90!orange,
			minimum size=5pt,
		}
	}
}

\newcommand{\vtree}[2]{%
	\begin{forest} 
		baseline, 
		4ary, 
		for root={label=left:{$T_{#1}$}} 
		#2 
	\end{forest}%
}
\begin{figure}[H]
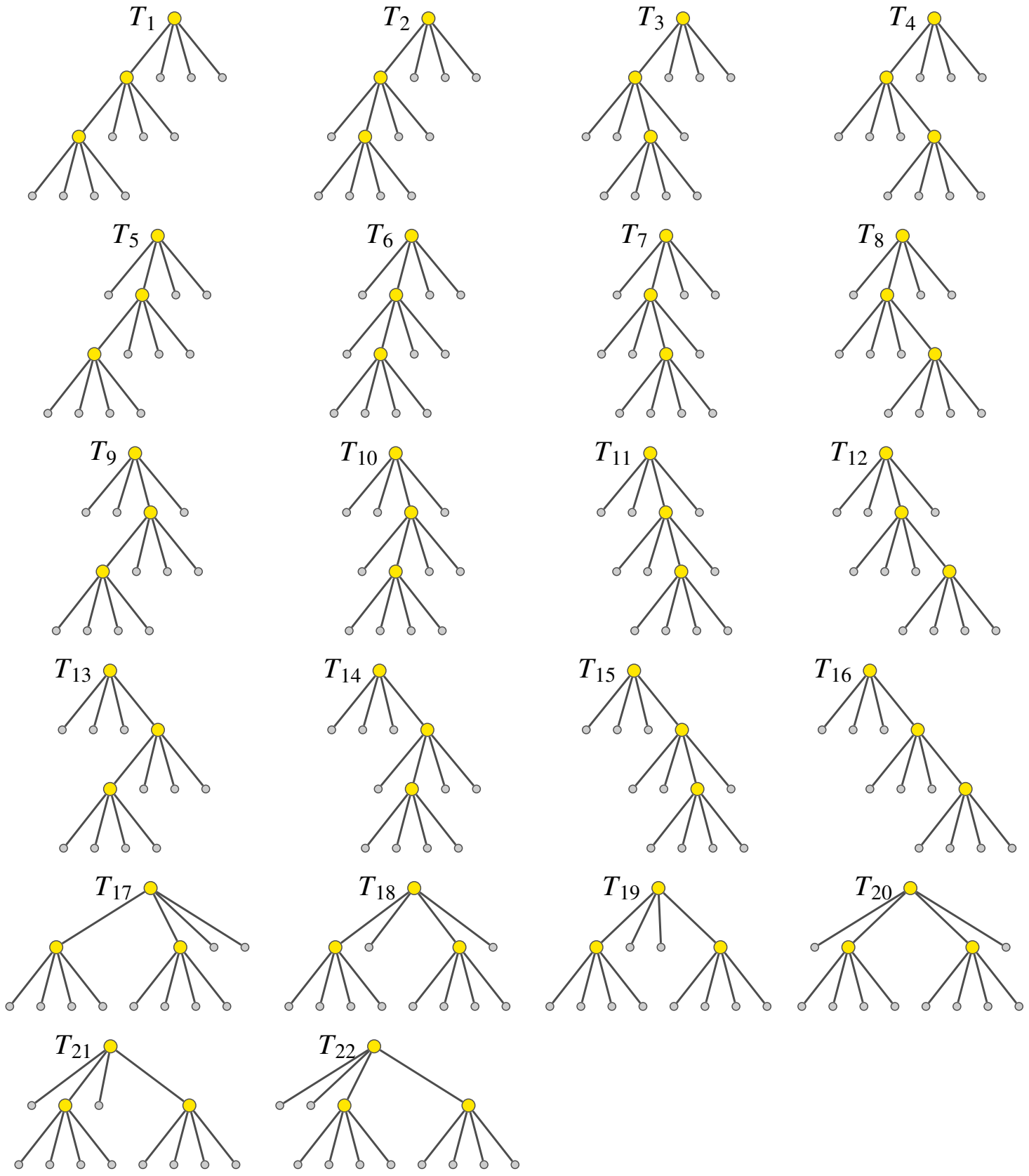

	\centering
	\begin{adjustbox}{max width=.6\textwidth}
		\renewcommand{\arraystretch}{1.5}
		\begin{tabular}{cccc}
			
			\vtree{1}{ [ [ [ [][][][] ] [][][] ] [][][] ] } &
			\vtree{2}{ [ [ [] [ [][][][] ] [][] ] [][][] ] } &
			\vtree{3}{ [ [ [][] [ [][][][] ] [] ] [][][] ] } &
			\vtree{4}{ [ [ [][][] [ [][][][] ] ] [][][] ] } \\
			
			\vtree{5}{ [ [] [ [ [][][][] ] [][][] ] [][] ] } &
			\vtree{6}{ [ [] [ [] [ [][][][] ] [][] ] [][] ] } &
			\vtree{7}{ [ [] [ [][] [ [][][][] ] [] ] [][] ] } &
			\vtree{8}{ [ [] [ [][][] [ [][][][] ] ] [][] ] } \\
			
			\vtree{9}{ [ [][] [ [ [][][][] ] [][][] ] [] ] } &
			\vtree{10}{ [ [][] [ [] [ [][][][] ] [][] ] [] ] } &
			\vtree{11}{ [ [][] [ [][] [ [][][][] ] [] ] [] ] } &
			\vtree{12}{ [ [][] [ [][][] [ [][][][] ] ] [] ] } \\
			
			\vtree{13}{ [ [][][] [ [ [][][][] ] [][][] ] ] } &
			\vtree{14}{ [ [][][] [ [] [ [][][][] ] [][] ] ] } &
			\vtree{15}{ [ [][][] [ [][] [ [][][][] ] [] ] ] } &
			\vtree{16}{ [ [][][] [ [][][] [ [][][][] ] ] ] } \\
			
			\vtree{17}{ [ [ [][][][] ] [ [][][][] ] [][] ] } &
			\vtree{18}{ [ [ [][][][] ] [] [ [][][][] ] [] ] } &
			\vtree{19}{ [ [ [][][][] ] [][] [ [][][][] ] ] } &
			\vtree{20}{ [ [] [ [][][][] ] [ [][][][] ] [] ] } \\
			
			\vtree{21}{ [ [] [ [][][][] ] [] [ [][][][] ] ] } &
			\vtree{22}{ [ [][] [ [][][][] ] [ [][][][] ] ] } &
			& \\
			
		\end{tabular}
	\end{adjustbox}
	\caption{Full $4$-ary trees with $3$ internal vertices}
	\label{fig:trees}
\end{figure}

\subsection{$\mathcal B$-paths and full $4$-ary trees}
In~\cite[Theorem 3.6]{KSS26}, Kim, Seo, and Shin showed that
the cardinality of $\bigcup_{n=m+1}^{2m}\mathcal B_n^{(m)}$  
is given by the $3$-Fuss–Catalan number~\cite[A002293]{OEIS}
\[
\frac{1}{3m+1}\binom{4m}{m}.
\]
{This is also the number of full \(4\)-ary trees with \(m\) internal vertices.}
Their proof was based on generating functions. We now give a bijective explanation of this enumeration by constructing an explicit correspondence between $\mathcal B$-paths and full $4$-ary trees.

\begin{thm}
For every positive integer \(m\), there is a bijection between the set of $\mathcal B$-paths with \(m\) {UD-}steps and the set of full $4$-ary trees with \(m\) internal vertices.
\end{thm}

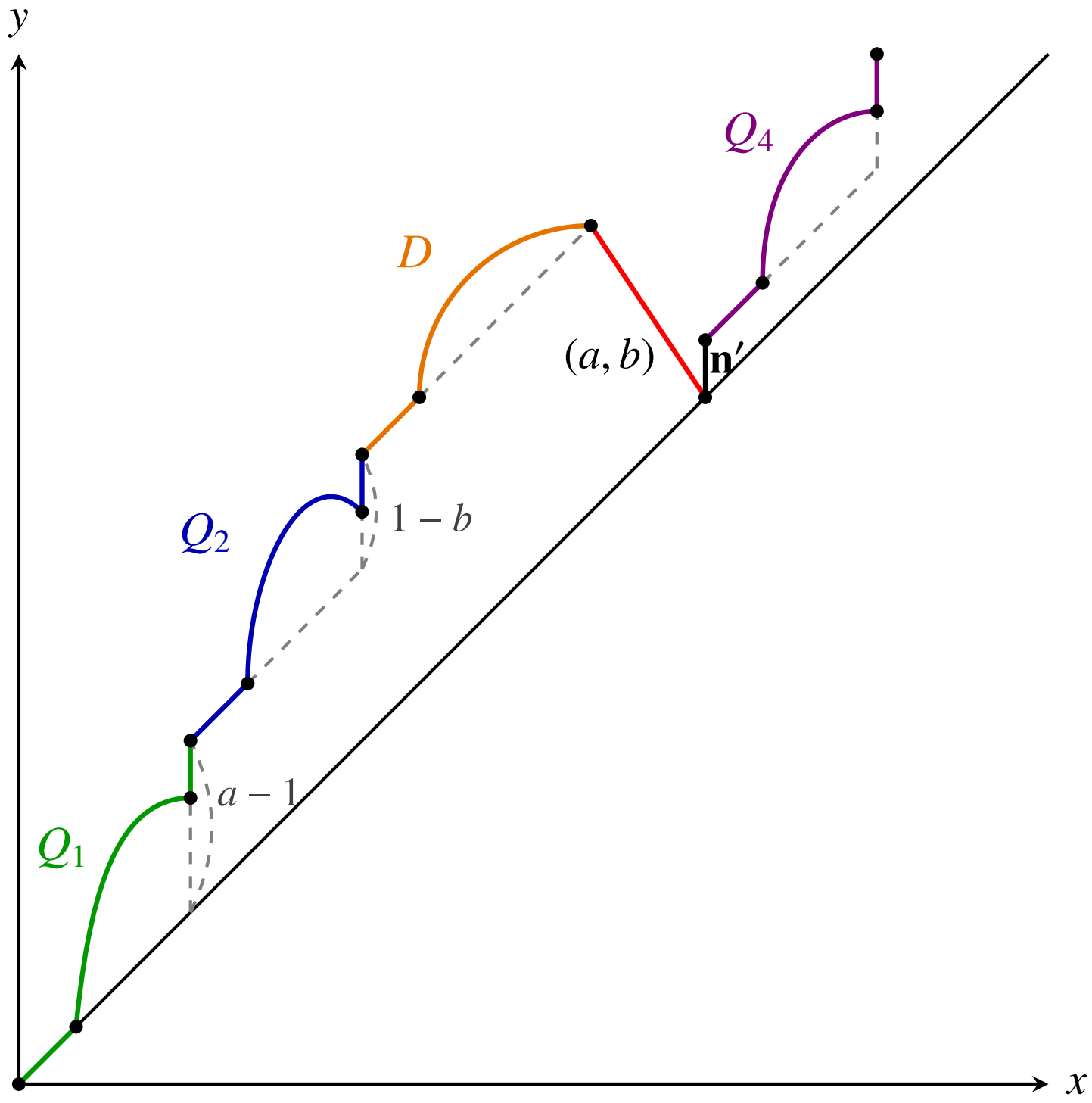
\begin{figure}[htbp]
		\centering
		\begin{tikzpicture}[scale=0.5, >=stealth]
			\draw[-stealth, thick] (1,1) -- (19,1) node[right] {\(x\)};
			\draw[-stealth, thick] (1,1) -- (1,19) node[above] {\(y\)};
			
			\draw[thick] (1,1) -- (19,19);
			
			\draw[very thick, green!60!black] (1,1) -- (2,2); 
			\draw[very thick, green!60!black] (2,2) .. controls (2.2, 4) and (2.6, 6) .. (4,6); 
			\draw[very thick, green!60!black] (4,6) -- (4,7); 
			\node[above left, green!60!black, font=\large] at (2.5, 4.5) {\(Q_1\)};
			
			\draw[very thick, blue!70!black] (4,7) -- (5,8); 
			\draw[very thick, blue!70!black] (5,8) .. controls (5, 10) and (6, 12) .. (7,11); 
			\draw[very thick, blue!70!black] (7,11) -- (7,12); 
			\node[above left, blue!70!black, font=\large] at (5.0, 10.0) {\(Q_2\)};
			
			\draw[dashed, thick, gray] (8,13) -- (11,16);
			\draw[very thick, orange!90!black] (7,12) -- (8,13); 
			\draw[very thick, orange!90!black] (8,13) to[bend left=45] (11,16); 
			\node[above left, orange!90!black, font=\large] at (8.5, 15) {\(D\)};
			
			\draw[very thick, red] (11,16) -- (13,13); 
			\node[below left] at (12.4, 14.3) {\((a,b)\)};
			\draw[very thick, black] (13,13) -- (13,14);
			\node[right, black] at (12.8, 13.7) {\(\north'\)};
			
			\draw[very thick, violet] (13,14) -- (14,15); 
			\draw[very thick, violet] (14,15) .. controls (14, 17) and (15, 18) .. (16,18); 
			\draw[very thick, violet] (16,18) -- (16,19); 
			\node[above left, violet, font=\large] at (14.5, 17) {\(Q_4\)};
			
			\draw[dashed, thick, gray] (4,4) -- (4,6);
			\node[right, darkgray, font=\small] at (4.2, 6.1) {\(a-1\)};
			\draw[dashed, thick, gray] (4,4) to[bend right=25] (4,7);
					
			\draw[dashed, thick, gray] (5,8) -- (7,10); 
			
			\draw[dashed, thick, gray] (7,10) -- (7,11);
			\node[right, darkgray, font=\small] at (7.2, 10.9) {\(1-b\)};
			\draw[dashed, thick, gray] (7,10) to[bend right=25] (7,12); 
			
			\draw[dashed, thick, gray] (14,15) -- (16,17); 
			
			\draw[dashed, thick, gray] (16,17) -- (16,18);
			\foreach \p in {(1,1), (2,2), (4,6), (4,7), (5,8), (7,11), (7,12), (8,13), (11,16), (13,13), (13,14), (14,15), (16,18), (16,19)} {
				\filldraw \p circle (3pt);
			}
		\end{tikzpicture}
		
		\caption{Decomposition of the $\mathcal{B}$-path $Q$.}
		\label{fig:path_decomposition}
	\end{figure}

\begin{proof}
We first show that every nonempty $\mathcal B$-path $Q$ can be uniquely decomposed into {a} $4$-tuple of $\mathcal{B}$-paths 
$$
(Q_1,Q_2,Q_3,Q_4).
$$
Iterating this decomposition gives the corresponding ordered $4$-ary tree.
	
A nonempty $\mathcal{B}$-path $Q$ can be expressed as
$$
Q=R (a,b) \,\north'\, Q',
$$
where {$\north'$} is the last north step {starting on} the main diagonal $y = x$.
Then $Q'$ is a $\mathcal{B}$-path and $R$ is a $\mathcal{D}_t$-path with $t = a-b$.
We set 
$$
Q_4 = Q'.
$$
The $\mathcal{D}_t$-path $R$ can be written as
$$
R=\alpha_1 \north \,\alpha_2 \north \,\cdots \alpha_t \north \,D,
$$
where each $\alpha_i$ is an $\mathcal{A}$-path and $D$ is a $\mathcal{D}_0$-path.
Since $a\ge 1$ and $b\le 1$ and 
$$
t=(a-1)+(1-b),
$$
we may define $Q_1$ and $Q_2$ by
$$
Q_1=\alpha_1 \north \,\alpha_2 \north \,\cdots \alpha_{a-1}\north
\quad\text{and}\quad
Q_2=\alpha_a \north \,\alpha_{a+1} \north \,\cdots \alpha_{t}\north.
$$
Both $Q_1$ and $Q_2$ are $\mathcal{B}$-paths, with $Q_1$ (respectively, $Q_2$) possibly empty when \(a=1\) (respectively, \(b=1\)).
Figure~\ref{fig:path_decomposition} shows 
the decomposition $$Q=Q_1\,Q_2\,D\,(a,b)\mathbf{n}'\,Q_4.$$
Finally, we associate a $\mathcal{B}$-path $Q_3$ with 
$D$.
Define
\[
f(D)=
\begin{cases}
\emptyset,
   &\text{if }D=\emptyset,\\
s_1\cdots s_{k-1}\north,
   &\text{if }D=s_1\cdots s_k
     \text{ and }s_k\text{ is a south step},\\
D\,\north,
   &\text{otherwise}.
\end{cases}
\]
We set
\[
Q_3=f(D).
\]
If $D=s_1\cdots s_k$ is nonempty, then its last step
$s_k$ cannot be a north step since $\height(D)=0$.
Hence $Q_3$ is a $\mathcal{B}$-path.
We therefore
obtain a $4$-tuple
$$
(Q_1,Q_2,Q_3,Q_4)
$$
of $\mathcal{B}$-paths from a nonempty $\mathcal{B}$-path  $Q$.

We now describe the inverse construction. Let $(P_1,P_2,P_3,P_4)$ be a $4$-tuple of $\mathcal{B}$-paths. From $P_1$ and $P_2$, we can recover the step 
$(a,b)$ by
\[
a=\height(P_1)+1
\quad\text{and}\quad
b=1-\height(P_2).
\]

It remains to recover $D$ from $P_3$. Define
\[
f^{-1}(P_3)=
\begin{cases}
\emptyset,
   & \text{if } P_3=\emptyset,\\
s_1\cdots s_{k-1}
\mathrm{\bf{s}},
   & \text{if } P_3=s_1\cdots s_{k-1}\north
     \text{ and } \height(P_3)\ge 2,\\
s_1\cdots s_{k-1},
   & \text{if } P_3=s_1\cdots s_{k-1}\north
     \text{ and } \height(P_3)=1,
\end{cases}
\]
where $\mathrm{\bf{s}}$ is the south step $\mathrm{\bf{s}}=(0,1-\height(P_3))$.
Then $D=f^{-1}(P_3)$ becomes a $\mathcal{D}_0$-path.
We reconstruct $Q$ as
\[
Q=P_1\,P_2\,D(a,b)\north \,P_4.
\]

We now apply this decomposition recursively. Associate the
distinguished step $(a,b)$ with an internal vertex and the four
$\mathcal{B}$-paths $Q_1,Q_2,Q_3,Q_4$ with its four ordered children. The
empty $\mathcal{B}$-path corresponds to a leaf. Repeating the decomposition
until all the resulting paths are empty therefore gives {a full}
$4$-ary tree.

At each application of the decomposition, exactly one UD-step,
namely $(a,b)$, is removed and exactly one internal vertex is created.
It follows that a $\mathcal{B}$-path $Q$ with $\ud(Q)=m$ corresponds to 
a full
$4$-ary tree with $m$ internal vertices.
This completes the proof.
	\end{proof}
Under the bijection in the above theorem, the
$\mathcal B$-path {$Q_i$} in Figure~\ref{fig:paths} corresponds to the full
$4$-ary tree $T_i$ in Figure~\ref{fig:trees}  for $1 \le i \le 22$.
{The step highlighted in red in each path is the distinguished step \((a,b)\) used in the decomposition.}

\subsection{Simple $H$-paths and ordered full $4$-ary forests}
\label{subsec:forest-bijection}

We now complete the bijective proof of
Theorem~\ref{thm:ISmt} by extending the preceding
construction to ordered forests of $4$-ary trees.

\begin{proof}[Proof of Theorem~\ref{thm:ISmt}]
For $m>0$, Lemma~\ref{lem:102000m} gives a bijection between
$\IS_{*,t}^{(m)}(102,000)$ and simple $H$-paths of height $t$
with $m-1$ 
UD-steps. Prepending the step $(1,1)$
gives a bijection between the latter paths and nonempty
$\mathcal{D}_t$-paths with $m$ UD-steps.

Let $R$ be such a $\mathcal{D}_t$-path. 
We may write
\[
R=\alpha_1\north\cdots\alpha_t\north D,
\]
where each $\alpha_i$ is an $\mathcal{A}$-path and
$D$ is a $\mathcal{D}_0$-path.
Set $Q_0=f(D)$, where $f$ is the bijection in the preceding
proof. Since $f$ preserves the number of UD-steps,
we obtain a tuple
\[
(\alpha_1,\ldots,\alpha_t,Q_0)
\quad\text{with}\quad
\ud(\alpha_1)+\cdots+\ud(\alpha_t)+\ud(Q_0)=m.
\]
Here $Q_0$ is a $\mathcal{B}$-path, with the empty path
allowed. Since each $\alpha_i$ contains at least one
UD-step, no such tuple exists when $m<t$, in
agreement with the formula. We therefore assume $m\geq t$.

We next apply the four-part decomposition in the preceding
proof to each $\alpha_i\north$. Since there is 
an empty
$\mathcal{B}$-path following $\alpha_i\north$,
the fourth component is empty. Thus $\alpha_i$
corresponds to a triple of $\mathcal{B}$-paths
\[
(Q_{i,1},Q_{i,2},Q_{i,3}),
\qquad
\ud(\alpha_i)=1+\sum_{j=1}^3\ud(Q_{i,j}).
\]

Replacing each $\alpha_i$ by this triple gives a tuple
\[
(Q_{1,1},Q_{1,2},Q_{1,3},\ldots,
 Q_{t,1},Q_{t,2},Q_{t,3},Q_0)
\]
of $3t+1$ $\mathcal{B}$-paths. Exactly one UD-step
is removed from each $\alpha_i$, so these paths have
$m-t$ UD-steps in total. Applying the preceding
tree bijection to each component gives an ordered
forest of $3t+1$ full $4$-ary trees with $m-t$
internal vertices. The empty $\mathcal{B}$-path
corresponds to a single leaf.

This construction is reversible. From the forest,
recover the $\mathcal{B}$-paths and group the first
$3t$ of them into successive triples. 
Each of those triples recovers $\alpha_1,\ldots,\alpha_t$
by doing the inverse construction with fourth component
$\emptyset$, and deleting its last north step.
Applying $f^{-1}$ to the
last $\mathcal{B}$-path recovers $D$, and hence $R$.
Deleting the initial $(1,1)$ and using
Lemma~\ref{lem:102000m} recovers the inversion sequence.

For $r\geq1$ and $k\geq0$, the number of ordered
forests of $r$ full $4$-ary trees with $k$
internal vertices is
\[
\frac{r}{4k+r}\binom{4k+r}{k},
\]
as follows from the cycle lemma applied to the preorder
words recording $3$ for an internal vertex and $-1$
for a leaf.
Taking $r=3t+1$ and $k=m-t$, we obtain
\[
\left|\IS_{*,t}^{(m)}(102,000)\right|
=\frac{3t+1}{4m-t+1}\binom{4m-t+1}{m-t}
=\frac{3t+1}{3m+1}\binom{4m-t}{m-t}.
\]
When $m=t>0$, the forest consists of $3t+1$
single-leaf trees. For $m=0$, the empty inversion
sequence has rank $0$ and corresponds to a
single-leaf tree. Thus the formula also holds
in the boundary cases, which completes the proof.
\end{proof}

\section{Refined enumeration of $(102,000)$-avoiding inversion sequences}
\label{sec-refined-enumeration}
In this section, 
we enumerate $(102,000)$-avoiding inversion sequences $e$ with respect to their length, 
number of distinct elements, and rank.

Let
\begin{align*}
B=\wtd{B}(x,y)&:=\sum_{n\ge 0}\sum_{m\ge0} \left|\wtd{\mathcal{B}}_{n}\pex{m}\right| y^m x^n,\\
D(x,y,z)&:=\sum_{n\ge 0}\sum_{m\ge0}\sum_{t\ge0} \left|\mathcal{D}_{n,t}\pex{m}\right| z^t y^m x^n,\\
E(x,y,z)&:=\sum_{n\ge 0}\sum_{m\ge0}\sum_{t\ge0} \left|\IS_{n,t}\pex{m}(102,000) \right| z^t y^m x^n.
\end{align*}
From~\cite[Section 4]{KSS26}, we have
\begin{align}
E(x,y,z)&=D(x,y,z),\label{eq:Exyz-Dxyz}\\
D(x,y,z)&=\frac{B-1}{x^2yB^2(B-z(B-1))},\label{eq:Exyz-Bxy}
\quad\text{and}\\
B&=1+xyB^2\left(xB^2-(x-1)(B-1)\right).
\label{eq:B0000}
\end{align}

Using \eqref{eq:Exyz-Dxyz} and \eqref{eq:Exyz-Bxy}, we have
\begin{equation} \label{eq:E_zt}
\left[z^t\right]E(x,y,z)=x^{-2}y^{-1}{(B-1)^{t+1}}{B^{-t-3}}.
\end{equation}
Thus we get
\begin{equation}\label{eq:Exyz_B}
\left|\IS_{n,t}\pex{m}(102,000) \right|=\left[x^n y^m\right] \left[z^t\right]E(x,y,z)=\left[x^{n+2} y^{m+1}\right]{(B-1)^{t+1}}{B^{-t-3}}.
\end{equation}
We arrive at the following enumerative result:

\begin{thm}\label{lem:form-bnm}
For nonnegative integers $n$, $m$ and $t$, we have
\begin{equation*} \label{eq:form-ISnmt}
\left|\IS_{n,t}\pex{m}(102,000) \right|=
\dfrac{1}{m+1}\binom{m+1}{2m-n}\sum_{j=0}^{\lfloor\frac{n-m-t}{2}\rfloor}\binom{n-m+1}{j}
\left[(t+1)\binom{n+m-t-j-1}{{n-m-t-2j}}-2\binom{n+m-t-j-1}{{n-m-t-2j-1}}\right],
\end{equation*}
{where} $\left\lceil n/2\right\rceil\leq m \leq n$ and $0\leq t \leq n-m$.
\end{thm}
\begin{proof} 
We use the convention that {$\binom{a}{0}=1$ for all integers $a$, and $\binom{a}{b}=0$ whenever $0\le a<b$ or $b<0$}.
\noindent Set $P(u):=xu^{2}\left(xu^2-(x-1)(u-1)\right)$, $C:=B-1$, and  $\phi(u):={u^{t+1}}{(1+u)^{-t-3}}$.
Then \eqref{eq:B0000} and \eqref{eq:Exyz_B} change to 
\begin{equation*}
C=y\,P\left(1+C\right)\quad\text{and}\quad \left|\IS_{n,t}\pex{m}(102,000) \right|=\left[x^{n+2} y^{m+1}\right]\phi(C).  
\end{equation*}
Applying the Lagrange inversion formula ~\cite[(2.1.1)]{Ges16} with respect to the variable $y$, 
we obtain that
\begin{equation*} \label{eq:eqn-LagranG}
\left[y^{m+1}\right]\phi(C)=\dfrac{1}{m+1}\left[u^{m}\right]\phi'(u) P\left(1+u\right)^{m+1}.
\end{equation*}
Since $\phi'(u)={u^{t}}(t+1-2u){(1+u)^{-t-4}}$, 
we have
\begin{align*}
\left[y^{m+1}\right]\phi(C) 
&=\dfrac{x^{m+1}}{m+1}\left[u^{m-t}\right](t+1-2u)(1+u)^{2m-t-2}\left( x(1+u+u^2)+u\right)^{m+1}.
\end{align*}
Thus, we can deduce that
\begin{align*}
\left[x^{n+2} y^{m+1}\right]\phi(C)
&=\dfrac{1}{m+1}\left[u^{m-t}\right](t+1-2u)(1+u)^{2m-t-2}\left[x^{n-m+1}\right]\left( x(1+u+u^2)+u\right)^{m+1}\\
&=\dfrac{1}{m+1}\binom{m+1}{n-m+1}\left[u^{n-m-t}\right](t+1-2u)(1+u)^{2m-t-2}\left( 1+u+u^2\right)^{n-m+1}\\
&=\dfrac{1}{m+1}\binom{m+1}{n-m+1}\left[u^{n-m-t}\right](t+1-2u)\sum_{j=0}^{n-m+1}\binom{n-m+1}{j}u^{2j}(1+u)^{n+m-t-j-1}\\
&=\dfrac{t+1}{m+1}\binom{m+1}{n-m+1}\sum_{j=0}^{n-m+1}\binom{n-m+1}{j}\binom{n+m-t-j-1}{n-m-t-2j}\notag\\
&\quad-\dfrac{2}{m+1}\binom{m+1}{n-m+1}\sum_{j=0}^{n-m+1}\binom{n-m+1}{j}\binom{n+m-t-j-1}{n-m-t-2j-1}.
\end{align*}
Restricting the range of summation to include only nonzero summands completes the proof.
\end{proof}
\begin{rem} 
The generating function \(E(x,y,z)\) satisfies a rather complicated functional equation given in~\cite[Theorem 4.3]{KSS26}. 
{In contrast, Theorem~\ref{lem:form-bnm} provides a relatively simple and explicit formula for the coefficients of \(E(x,y,z)\).}
\end{rem}

Consider $E(x,y,1)$ which is the generating function for $\left|\IS_{n}\pex{m}(102,000) \right|$.
From \eqref{eq:Exyz-Bxy} with $z=1$, we have
\begin{equation}\label{eq:Exy1-B}
E(x,y,1)=\frac{B-1}{x^2 y B^2}.
\end{equation}
Replacing $\phi(u)$ by $\phi(u)=\frac{u}{(1+u)^2}$ and following the proof of Theorem~\ref{lem:form-bnm}, we obtain the following corollary.
\begin{cor}\label{cor:ISnm}
For nonnegative integers $n$ and $m$, we have
\begin{equation*} \label{eq:form-ISnm}
\left|\IS_{n}\pex{m}(102,000) \right|=
\dfrac{1}{m+1}\binom{m+1}{2m-n}\sum_{j=0}^{\lfloor\frac{n-m}{2}\rfloor}\binom{n-m+1}{j}\left[\binom{n+m-j}{2m+j}-\binom{n+m-j}{2m+j+1}\right].
\end{equation*}
for $\left\lceil n/2\right\rceil\leq m \leq n$.
\end{cor}
This result also gives a simpler formula than that in~\cite[Theorem 4.1]{KSS26}.
{Table}~\ref{tab:ISmn} shows the values of $\left|\mathcal{IS}_{n}^{(m)}(102,000)\right|$ for $m=1,\ldots ,8$ and $n=1,\ldots ,16$.

\begin{table}[t]
\centering
\begin{tabular}{c|cccccccccccccccccccccccccc}
\noalign{\smallskip}\noalign{\smallskip}
\(n \backslash m\)&& 1 && 2 && 3 && 4 && 5 && 6 && 7 && 8 \\ 
\hline
1 && 1 && 0 && 0 && 0 && 0 && 0 && 0 && 0 \\ 
2 && 1 && 1 && 0 && 0 && 0 && 0 && 0 && 0 \\ 
3 && 0 && 4 && 1 && 0 && 0 && 0 && 0 && 0 \\ 
4 && 0 && 4 && 9 && 1 && 0 && 0 && 0 && 0 \\ 
5 && 0 && 0 && 23 && 16 && 1 && 0  && 0 && 0 \\ 
6 && 0 && 0 && 19 && 76 && 25 && 1 && 0 && 0 \\ 
7 && 0 && 0 && 0 && 146 && 190 && 36 && 1 && 0 \\ 
8 && 0 && 0 && 0 && 101 && 630 && 400 && 49 && 1 \\ 
9 && 0 && 0 && 0 && 0 && 972 && 2010 && 749 && 64 \\ 
10 && 0 && 0 && 0 && 0 && 576 && 5160 && 5285 && 1288 \\ 
11 && 0 && 0 && 0 && 0 && 0 && 6658 && 19943 && 12124 \\ 
12 && 0 && 0 && 0 && 0 && 0 && 3445 && 41895 && 62650 \\ 
13 && 0 && 0 && 0 && 0 && 0 && 0 && 46475 && 189784 \\ 
14 && 0 && 0 && 0 && 0 && 0 && 0 && 21323 && 337876 \\ 
15 && 0 && 0 && 0 && 0 && 0 && 0 && 0 && 328786 \\ 
16 && 0 && 0 && 0 && 0 && 0 && 0 && 0 && 135439 \\ 
\end{tabular}
\linebreak
\caption{The number of \((102,000)\)-avoiding inversion sequences $e$ of length \( n \) with $\dist(e)=m$}\label{tab:ISmn}
\end{table}

\begin{rem}
The formulas in Theorem~\ref{lem:form-bnm} and {Corollary~\ref{cor:ISnm}} yield double-sum expressions for
$$\left|\IS_{n,t}(102,000)\right|\quad \text{and} \quad \left|{\IS_{n}}(102,000)\right|$$
after summing over $m=\lceil n/2 \rceil, \ldots, n$.
It would be interesting to simplify these double sums into closed forms.
Another natural problem is to find {bijective proofs} of
Theorem~\ref{lem:form-bnm} {and} Corollary~\ref{cor:ISnm}.
\end{rem}

\section*{Acknowledgments}

Soon-Yi Kang, Seonkyung Kim, and Seunghyun Seo were partially supported by Basic Science Research Program through the National Research Foundation of Korea (NRF) funded by the Ministry of Education(RS-2025-25415913).
Soon-Yi Kang and Seonkyung Kim were supported by the National Research Foundation of Korea (NRF) grant funded by the Korean government (MSIT)(RS-2026-25606469)


\end{document}